\documentclass[a4paper,11pt]{article}
\usepackage{float} 
\usepackage{amsmath}
\usepackage{amsthm}
\usepackage{graphicx} 
\usepackage{latexsym}
\usepackage{amsfonts}
\usepackage{amssymb}
\usepackage{xcolor}

\newtheorem{theorem}{Theorem}
\newtheorem{lemma}[theorem]{Lemma}
\newtheorem{proposition}[theorem]{Proposition}
\newtheorem{corollary}[theorem]{Corollary}

\usepackage{enumerate}

\theoremstyle{definition}

\newtheorem{remark}[theorem]{Remark}

\newcommand{\R}{\mathbb R}

\newcommand{\Pf}{\mathrm{pf}}
\newcommand{\pr}{\mathbf P}
\newcommand{\E}{\mathbf E}

\newcommand{\C}{\mathcal{C}}

\newcommand{\CABM}{\mathrm{CABM}(\theta)}

\newcommand{\Dgback}{\widehat D^{g, T}}
\newcommand{\Da}{D^{a\sqrt{\cdot}}}

\title{Non-crossing probability of a square-root boundary by coalescing and annihilating Brownian motions}
\author{Will FitzGerald\thanks{Email: william.fitzgerald@manchester.ac.uk}\\ University of Manchester}

\begin{document}

\maketitle
\begin{abstract}
We consider the leftmost (or smallest) particle in a system of coalescing and annihilating Brownian motions started from a half-space entrance law. We prove a Fredholm Pfaffian formula for the probability that the leftmost particle never crosses a curve $g$ satisfying some mild regularity conditions. We find the tail behaviour of the probability that the leftmost particle in this system does not cross a square-root barrier with expressions for the leading order exponent and constant term in terms of integrals involving the parabolic cylinder function. 
\end{abstract}

\paragraph{2020 MSC classes.} Primary 60G55, 60K35; secondary 60J90.

\section{Introduction}

We consider a particle system of coalescing and annihilating Brownian motions which we call $\CABM$ in which particles evolve as independent Brownian motions until they meet when the colliding particles instantaneously react by either annihilating with probability $\theta \in [0, 1]$ or coalescing with probability $1-\theta$, after which the particles continue evolving with the same dynamics. The particle system can be started from any finite deterministic initial condition and from certain entrance laws. The entrance law we are concerned with is a half-space entrance law on $[b, \infty)$, informally corresponding to particles started from every position in $[b, \infty)$ at time zero. This can be interpreted by taking an initial condition given by an Poisson point process with an inhomogeneous intensity $(\lambda(x))_{x \in \mathbb{R}}$ given by $\lambda(x) = \lambda \mathbf{1}_{\{x \in [b, \infty)\}}$ and taking a limit as $\lambda \uparrow \infty$; alternatively it can be interpreted by approximation by a lattice model, see Theorem 2B of~\cite{GPTZ}. The point process of 
particles in $\CABM$ started from the half-space entrance law on $[b, \infty)$ is locally finite for any positive time and its law can be characterised through dualities, see~\cite{GPTZ, TZ}. With this initial condition, there is a leftmost (or smallest) particle and our interest is in understanding the evolution of this particle and its dependence on the interaction parameter $\theta$.

Consider the non-crossing probability of a boundary $g : [0, \infty) \rightarrow \R$ with $g(0) = 0$ by the leftmost particle $(L_t)_{t \geq 0}$ in CABM$(\theta)$ started from a half-space entrance law on $[b, \infty)$ with $b > 0$ given by
\begin{equation}\label{eq:general}
 P_{\theta,g,b}(T)
 =\pr^{\mathrm{CABM}(\theta)}_{[b, \infty)}\bigl(L_t\geq g(t)\text{ for every }0<t\leq T\bigr).
\end{equation}

The non-crossing probability of a barrier at zero, corresponding to $g \equiv 0$, has been studied starting from the work of Derrida, Hakim and Pasquier~\cite{derrida} and is named a persistence problem. 
The motivation for studying this probability arose from the interpretation of coalescing and annihilating Brownian motions as boundaries of a diffusive scaling limit of the $q$-state Potts model evolving under Glauber dynamics. In this interpretation, the probability in \eqref{eq:general} for $g \equiv 0$ corresponds to the probability that the origin remains in the same state up to time $T$ in a one-sided $q$-state Potts model. 

We will particularly focus on the case $g(t) = a\sqrt{t}, t \geq 0$ with $a \in \R$.
The probability that a Brownian motion started at $b > 0$ stays above a square-root boundary $(a\sqrt{t} : t \geq 0)$ for $a \in \mathbb{R}$ was considered by Novikov~\cite{novikov} who showed that
for $b > 0$,
\[
\pr_{b}(B_t \geq a\sqrt{t}, 0 \leq t \leq T) \sim \chi(a, b) T^{-\alpha_a/2}, \quad T \rightarrow \infty
\]
where $\alpha_a = \inf\{\nu > 0 : D_{\nu}(a) = 0\}$, $D_{\nu}(z)$ is the parabolic cylinder function and $\chi(a, b)$ is a positive constant.
This was extended by Uchiyama~\cite{uchiyama} to replace the exact square-root boundary by more general boundaries
and to understand the constant factor via space-time harmonic functions in $a, b$. For recent work and a more detailed historical discussion we refer to~\cite{dhsw}.

The aim of this paper is to find the analogous asymptotic for the non-crossing probability of the square-root boundary by the leftmost particle of $\CABM$. 
We are able to give an expression for the leading order exponent for any 
$a \in \mathbb{R}, \theta \in (0, 1]$ in terms of integrals involving parabolic cylinder functions. Moreover, we obtain integral expressions for the constant term in the asymptotic in terms of $a, b$ and $\theta$; these again involve the parabolic cylinder function. We exclude the case $\theta = 0$, however, in this case the leftmost particle in a coalescing particle system is simply a Brownian motion; the limit of the leading order exponent as $\theta \downarrow 0$ agrees with Novikov~\cite{novikov}.

We first study exit measures. Consider coalescing and annihilating Brownian motions as a collection of paths in the space-time plane $[0, \infty) \times \mathbb{R}$. We consider a region 
$D^g = \{(t, x): x > g(t)\}$. Whenever a particle hits the boundary $\partial D^g$ it is frozen and plays no further role in the evolution. The frozen positions can be described by one coordinate due to the continuity of paths; we use the time co-ordinate. We call the time coordinate of the collection of frozen particles on the boundary $\partial D^g$ the exit measure from $D^g$ which is a point process on $[0, \infty)$. 

To describe our results about the exit measure from $D^g$ we first introduce Pfaffian point processes; these play an important role in the study of coalescing and annihilating particle systems, see~\cite{derrida, FTZ, GPTZ, TZ}. 
Let $A = (a_{ij})_{i, j = 1}^{2n}$ be a $2n \times 2n$ antisymmetric matrix and define 
\[
\text{pf}(A) = \sum_{\sigma \in \Pi_{2n}} \text{sgn}(\sigma) \prod_{j=1}^{n} a_{\sigma(2j-1)\sigma(2j)}
\]
where $\Pi_{2n} = \{\sigma \in S_{2n}: \sigma(1) < \sigma(3) < \ldots < \sigma(2n-1); \sigma(2i-1) < \sigma(2i), i = 1, \ldots, n\}$.
We consider matrix kernels $\mathbf{K} : \mathbb{R}^2 \rightarrow M_{2 \times 2}(\mathbb{R}),$
\[
\mathbf{K}(x, y) = \left( \begin{matrix} K_{11}(x, y) & K_{12}(x, y) \\
K_{21}(x, y) & K_{22}(x, y) \end{matrix}\right) \text{ for all } x, y \in \mathbb{R}
\] 
satisfying $K_{ij}(x, y) = -K_{ji}(y, x)$ for $x, y \in \mathbb{R}$ and $i, j \in \{1, 2\}$. 
A simple point process $X$ is a Pfaffian point process on $I \subset \mathbb{R}$ if the joint intensities exist and are given for any $n \geq 1$ by 
\begin{equation}
\label{intensities}
\rho^{(n)}(x_1, \ldots, x_n) = \mathrm{pf}(\mathbf{K}(x_i, x_j) : 1 \leq i, j \leq n) \text{ for a.e. } x_1, \ldots, x_n \in I.
\end{equation}
In general the kernel in a Pfaffian point process can take complex values; we
only have real-valued kernels.
A matrix kernels has derived form if for a.e. $x, y \in I$,
\begin{equation}
\label{derived_form}
\mathbf{K}(x, y) = \left( \begin{matrix} \mathrm{sgn}(y - x) + K(x, y) & -\partial_y K(x, y) \\
- \partial_x K(x, y) & \partial_x \partial_y K(x, y) \end{matrix} \right).
\end{equation}
We assume that the derivatives exist a.e. and the reason for this weaker requirement rather than $K \in C^2(\R^2)$
as in~\cite{FTZ} 
is discussed in~\eqref{pf_eq} and Appendix~\ref{app}.
On the diagonal,
$\mathbf{K}_{12}(x, x) = -\lim_{h \downarrow 0} h^{-1}K(x, x+h)$ must exist
with $\mathbf{K}_{11}(x, x) = \mathbf{K}_{22}(x, x) = 0$ 
and $\mathbf{K}_{21}(x, x) = - \mathbf{K}_{12}(x, x)$. Our kernels will then take the form $p \mathbf{K}$ where $\mathbf{K}$ is in derived form.
The probability of a gap in a point process $X$ can be expressed as an alternating sum in terms of the joint intensities whenever the series is absolutely convergent, see~\cite{daley_vere_jones}. We define the Fredholm Pfaffian
\[
\text{Pf}_{[a, b]}(\mathbf{J} - \mathbf{K}) :=  \sum_{n=0}^{\infty} \frac{(-1)^n}{n!} \int_{[a, b]^n} 
\text{pf}(\mathbf{K}(x_i, x_j): 1 \leq i, j \leq n) dx_1 \ldots dx_n.
\]
The term in the sum corresponding to $n = 0$ is taken to be $1$.
When the joint intensities of a point process $X$ are given by~\eqref{intensities} then the probability of a gap is given by a Fredholm Pfaffian: for any $a < b,$ 
\[
\pr(X(a, b) = 0) = \text{Pf}_{[a, b]}(\mathbf{J} - \mathbf{K}).
\]

We first prove that the exit measure from $D^g$ is a Pfaffian point process,
extending Theorem 9 of~\cite{FTZ} from the case $g \equiv 0$ to more general boundaries.

Let $q_t(dx)$ denote the law of $\sup_{0 \leq s \leq t} (B(t) - B(s) + g(t-s))$. The restriction of $q$ to $(0, \infty)$ is absolutely continuous, however, $q$ may have an atom at zero.
\begin{theorem}
\label{pfaffian_general_initial}
Let $0 < \theta \leq 1$ and consider $\mathrm{CABM}(\theta)$ started from $\mu$ a deterministic locally finite simple point measure on $[\delta, \infty)$ for some $\delta > 0$. Suppose that $g \in C([0, \infty)) \cap W^{1, 2}_{\mathrm{loc}}((0, \infty))$ and $g(0) = 0$.
The exit measure from $D^g$ is a Pfaffian point process on $(0, \infty)$ with a matrix kernel $(1+\theta)^{-1} \mathbf{K}$ in derived form where for $s < t$,
\begin{align*}
K(s, t) & = \int_{0 \leq y_1 < y_2} ((-\theta)^{\mu(y_1, y_2)}-1)  \mathrm{det}\left(\begin{matrix} q_s(dy_1) & q_t(dy_1) \\
q_s(dy_2) & q_t(dy_2) \end{matrix} \right).
\end{align*}
When the initial condition is Poisson with a bounded intensity $\lambda :(0, \infty) \rightarrow [0, \infty)$
then the exit measure from $D^g$ is a Pfaffian point process on $(0, \infty)$ with a matrix kernel $(1+\theta)^{-1} \mathbf{K}$ in derived form where for $s < t$,
\begin{align*}
K(s, t) & = \int_{0 \leq y_1 < y_2} (e^{-(1+\theta)\int_{y_1}^{y_2} \lambda(x) dx}-1)  \mathrm{det}\left(\begin{matrix} q_s(dy_1) & q_t(dy_1) \\
q_s(dy_2) & q_t(dy_2) \end{matrix} \right).
\end{align*}
\end{theorem}

This characterises the law of the leftmost particle.
We now specialise to the square-root boundary and the half-space entrance law on $[b, \infty)$.
The push forward of a Pfaffian point process $X$ under a map $\Phi$ that is a $C^1$ strictly decreasing diffeomorphism is another Pfaffian point process with a matrix kernel in derived form with the scalar kernel given by $K'(x, y) = -K(\Phi^{-1}(x), \Phi^{-1}(y))$, see Lemma 4 of~\cite{FTZ}; the minus sign is not present since strictly increasing is assumed there. 
Let $\Da = \{(t, x): x > a\sqrt{t}\}$.
We apply the map $\Phi(x) = -\frac{1}{2} \log(x/b^2)$ to the exit measure from $\Da$ which leads to a kernel that is suitable for asymptotic analysis. The kernel will be expressed in terms of $M_a = \sup_{0 \leq t \leq 1} B_t + a \sqrt{t}$; in particular the density of $\log M_a$, which we denote by $\rho : \mathbb{R} \rightarrow [0, \infty)$. 
The law of iterated logarithm gives $M_a > 0$ a.s. and the existence and regularity of $\rho$ follows from~\eqref{parabolic_identity} and the estimate in~\eqref{fourier_estimate}.
\begin{corollary}
\label{pfaffian_thm}
Let $0 < \theta \leq 1$ and consider $\CABM$ started from the half-space entrance law on $[b, \infty)$ for $b > 0$.
The push-forward point process by the map $\Phi(x) = -\frac{1}{2} \log(x/b^2)$ of the exit measure from $\Da$ is a Pfaffian point process on $\mathbb{R}$ 
where the matrix kernel equal $(1+\theta)^{-1}\mathbf{K}$ and $\mathbf{K}$ is in the derived form of Equation~\eqref{derived_form}. The scalar kernel is given in terms of the probability density function $\rho : \mathbb{R} \rightarrow [0, \infty)$,
\begin{align*}
K(x_1, x_2) = \int_{-\infty}^{0} \mathrm{det}\left(\begin{matrix}  \int_{-\infty}^{x_1-v} \rho(z) dz &  \int_{-\infty}^{x_2-v} 
\rho(z)dz \\
\rho(x_1 - v) & \rho(x_2 - v) \end{matrix} \right) dv, \quad x_1 < x_2.
\end{align*}
\end{corollary}

For $g(t) = a\sqrt{t}$, the probability in~\eqref{eq:general} of the event of non-crossing for the leftmost particle up to time $T$ equals the probability that the interval $[-1/2 \log(T/b^2), \infty)$ is empty in the exit measure from $\Da$ in the transformed coordinates of Corollary~\ref{pfaffian_thm}.
Hence, the probability of non-crossing is expressed in terms of a Fredholm Pfaffian with the matrix kernel given in Corollary~\ref{pfaffian_thm}. 
The asymptotics of Fredholm Pfaffians have been analysed for general classes of matrix kernels in~\cite{FTZ} and the kernel in
Corollary~\ref{pfaffian_thm} is exactly in the non-translation invariant form of matrix kernels for Theorem 3 of~\cite{FTZ}. 
Hence, we obtain asymptotics for the probability of non-crossing as a consequence.

The asymptotic consequences will rely on known facts about $M_a = \sup_{0 \leq t \leq 1} B_t + a \sqrt{t}$.
Let $\tau_a = \inf\{s > 0: B_s + a\sqrt{s} \geq 1\}$. The identity $M_a \stackrel{d}{=} \tau_a^{-1/2}$ holds. 
Novikov~\cite{novikov} characterises the distribution of $M_a$ in terms of the parabolic cylinder function $D_\nu(z)$. 
Later, we need that $D_{\nu}(z)$ is an entire function in $\nu, z$ and that if $\nu \leq 0$ then $D_{\nu}(x) \neq 0$ for all $x \in \mathbb{R}$.
For $a \in \mathbb{R}$, let 
$\alpha_a = \inf\{\nu> 0 : D_{\nu}(a)=0\}$. Novikov established that for all real $q > -\alpha_a,$
\begin{equation}
\label{parabolic_identity}
\E[M_a^q] = \frac{e^{-a^2/4}}{D_{-q}(a)}.
\end{equation}
Analytic continuation establishes that this identity holds for all $q \in \mathbb{C}$ with $\Re(q) > -\alpha_a$. We use this identity along the real line for $q > -\alpha_a$ and along the imaginary axis.

To state our main asymptotic result we need the following notation. For \(0<\theta\leq1\), put $
 p=1/(1+\theta)$ and $
 \beta=4p(1-p).$
For $0 < \theta < 1$ and any $a \in \mathbb{R}$ there is a unique root \(\phi_{\theta,a}\in(0,\alpha_a)\) of $\beta e^{-a^2/2} =  D_{\phi_{\theta, a}}(a) D_{-\phi_{\theta, a}}(a),$ see Equation~\eqref{unique_root}.
For \(\theta=1\), set \(\phi_{1,a}=0\).
\begin{theorem}
\label{thm:main}
For $a \in \mathbb{R}, b>0$ and \(0<\theta\leq1\), there is a finite real number
\(c(\theta,a)\) such that
\begin{align*}
& \log \pr^{\mathrm{CABM}(\theta)}_{[b, \infty)}\bigl(L_t\geq a\sqrt{t} \text{ for every }0<t\leq T\bigr)\\
 &=-\kappa(\theta,a)\log(T/b^2)+c(\theta,a)+o(1),
 \qquad T\rightarrow\infty,
\end{align*}
where
\begin{equation*}
 \kappa(\theta,a)=\frac{\phi_{\theta,a}}2
 -\frac1{8\pi}\int_{-\infty}^{\infty}\log\left(1-\beta \frac{e^{-a^2/2}}{D_{ik}(a)D_{-ik}(a)}\right)d k.
\end{equation*}
\end{theorem}
An expression for $c(\theta, a)$ is given in Equations~\eqref{constant2} and~\eqref{constant1}.

\begin{remark}[Coalesence]
The case $\theta = 0$ corresponding to coalesence is excluded since Theorem 3 of~\cite{FTZ} does not apply to $\theta = 0$. The limit as $\theta \rightarrow 0$ agrees with the non-crossing of a square-root boundary by a single Brownian motion which is the leftmost particle in a coalescing system. 
To establish this, first recall that $D_{\nu}(x) \neq 0$ for all $\nu \leq 0, x \in \mathbb{R}$.
Therefore, as $\beta \rightarrow 0$ the solution $\phi_{\theta, a}$ to $
\beta e^{-a^2/2} =  D_{\phi_{\theta, a}}(a) D_{-\phi_{\theta, a}}(a)$
converges to $\alpha_a = \inf\{ \nu > 0: D_{\nu}(a)=0\}.$ The integral term tends to zero. Thus the leading order exponent agrees with the non-crossing of a square root boundary by a Brownian motion from~\cite{novikov}.
\end{remark}

\begin{remark}[Constant barrier]
Theorem~\ref{thm:main} generalises Corollary 8 of~\cite{FTZ} to the case $a \neq 0$.
To check agreement with \cite{FTZ} at $a = 0$ we need two facts: the parabolic cylinder function at zero satisfies $D_{\nu}(0) = \frac{2^{\nu/2}\pi^{1/2}}{\Gamma(\frac{1-\nu}{2})}$ for all $\nu \in \mathbb{C}$
and Euler's reflection formula for the Gamma function that $\Gamma(z)\Gamma(1-z) = \frac{\pi}{\sin(\pi z)}$ for $z \notin \mathbb{Z}$. 
By definition, $\phi_{\theta, 0}$ is a solution of $
\beta = D_{\phi_{\theta, 0}}(0) D_{-\phi_{\theta, 0}}(0)$. 
Hence, $\phi_{\theta, 0}$ is a solution of $\beta = \cos(\pi \phi_{\theta, 0}/2)$ and 
from this we find $
\phi_{\theta, 0} = \frac{2}{\pi} \text{arccos}(4p_{\theta}(1-p_{\theta})). $
Next, the integrand in the second term in $\kappa(\theta, 0)$ in can be simplified as follows,\[
D_{ik}(0)D_{-ik}(0)
 = \frac{\pi}{\Gamma((1-ik)/2) \Gamma((1+ik)/2)}  = \frac{1}{(\text{sech}(k\pi/2))}.
\]
Putting this together we establish agreement with Corollary 8 of~\cite{FTZ} at $a = 0$. 
\end{remark}

\begin{remark}[More general barriers]
Suppose that $g: [0, \infty) \rightarrow \mathbb{R}$ satisfies $a\sqrt{t} + m_1 \leq g(t) \leq a\sqrt{t} + m_2$ for some 
$m_1 < m_2 < b$. Then the non-crossing event for $g$ can be sandwiched between two square-root boundaries to which Theorem~\ref{thm:main} applies. 
Hence, as $T \rightarrow \infty$
\[
\log \pr^{\mathrm{CABM}(\theta)}_{[b, \infty)}\bigl(L_t\geq g(t) \text{ for every }0 \leq t\leq T\bigr) = -\kappa(\theta, a)\log(T) + O(1).
\]
In a similar manner, for $c \in \R$ and $0 < \gamma < 1/2$, using $\lim_{a \rightarrow 0} \kappa(\theta, a) =\kappa(\theta, 0),$
\[
\lim_{T \rightarrow \infty} \frac{\log \pr^{\mathrm{CABM}(\theta)}_{[b, \infty)}\bigl(L_t\geq ct^{\gamma} \text{ for every }0 \leq t\leq T\bigr)}{\log(T)} = -\kappa(\theta, 0).
\]
It is likely that more general boundaries can be analysed in a similar way. This requires a more detailed analysis that we 
do not pursue here.
\end{remark}

\section{The proof of Theorem \ref{pfaffian_general_initial}}
\label{sec:pfaffian}

Suppose throughout that $g \in C([0, \infty)) \cap W^{1, 2}_{\mathrm{loc}}((0, \infty))$ and $g(0) = 0$.

\subsection{Product ratio moments for an annihilating system}
\label{product_moments}

Fix $T >0$ and let $\Dgback = \{(t, x) : x > g(T-t), 0 \leq t \leq T\}$. This region will correspond after a duality to particle paths run backwards in time.

Let $B_1, \ldots, B_{2n}$ be an independent collection of Brownian motions.
Let $p +q = 2n$. 
Suppose that at time $s \in [0, T]$ we have $p$ future times $T-t_{p} < \ldots < T-t_{1} \in [s, T)$ at which particles will be immigrated into the system from the boundary at space-time positions $(T-t_1, g(t_1)), \ldots, (T-t_p, g(t_p))$
and $q$ active particles at space-time positions $(s, x_{p+1}), \ldots, (s, x_{2n})$ 
with $g(T-s) \leq x_{p+1} < \ldots < x_{2n}.$ If a particle is immigrated into the system when a particle is at the boundary then both particles are instantly annihilated.
Let $z_1, \ldots, z_{2n}$ denote the full collection of space-time starting positions ordered $(T-t_1, g(t_1)), \ldots, (T-t_p, g(t_p)), (s, x_{p+1}), \ldots, (s, x_{2n}).$ 
For $j = 1,\ldots, p$ and $t \in [T-t_j, T]$ let
\begin{equation}
Y_j(t) =  \sup_{T-t_j \leq r \leq t}(B_j(t) - B_j(r) + g(T-r)).
\end{equation}
For $j = p+1,\ldots, 2n$ and $t \in [s, T]$ let 
\begin{equation}
Y_j(t) = \max(x_j + B_j(t)-B_j(s), \sup_{s \leq r \leq t}(B_j(t) - B_j(r) + g(T-r))).
\end{equation}
These are Skorokhod constructions of Brownian motions reflected at $\partial \Dgback$ started from $(z_1, \ldots, z_{2n})$. We let $(Y(t))_{0 \leq t \leq T} = (Y_1(t), Y_2(t), \ldots)_{0 \leq t \leq T}$ denote the system of annihilating 
Brownian motions with the law of each particle specified above. 

\begin{lemma}
\label{triple}
Almost surely, there are no triple collision in $(Y(t))_{0 \leq t \leq T}$.
\end{lemma}

\begin{proof}
The condition $g \in W^{1, 2}_{\text{loc}}((0, \infty))$ means that we can subtract the boundary from the particle system and the resulting drift can be interpreted as a change of measure by Girsanov's theorem for all $0 \leq t < T$.
Hence, almost surely there are no triple collisions for $t \in [0, T)$.  A triple collision cannot occur at time $T$ since the top two particles are free Brownian motions which almost surely do not collide at a prescribed time $T$. \end{proof}

\begin{lemma}
\label{product_moment}
Let $T > 0$. 
Let $u, v : [0, \infty) \rightarrow \mathbb{R}$ be measurable and such that $(u(x) v(y): 0 \leq x \leq y)$ is bounded. 
Define \[
M_{u, v}(Y(T)) = \prod_{i \geq 1} u(Y_{2i-1}(T)) \prod_{i \geq 1} v(Y_{2i}(T))
\]
where an empty product has value $1$. 
Then 
\[
\E [M_{u, v}(Y(T))] = \mathrm{pf}\bigl(\E[M_{u, v}((Y_i(T), Y_j(T))] : 1 \leq i < j \leq 2n \bigr)
\]
where the expectation on the left hand side involves the full annihilating process $Y$ started from points $(z_1, \ldots, z_{2n})$ 
and the expectation inside the Pfaffian involves the annihilating pair $(Y_i, Y_j)$ started from $(z_i, z_j)$.
\end{lemma}

\begin{proof}
We prove the statement by induction on $n$, retaining always an even number $2n = p+q$ for the sum
of active particles and particles waiting to be immigrated into the system.

Let $(\mathcal{F}_s : 0 \leq s \leq T)$ be defined by $\mathcal{F}_s = \sigma(B_j(r) : 0 \leq r \leq s, j = 1, \ldots, 2n)$.
Let $1 \leq i < j \leq 2n$ and define for $s \in [0, T]$,
\[
Z_{ij}(s) = \E[M_{u, v}((Y_i(T), Y_j(T))  \vert \mathcal{F}_s]
\]
with $Z_{ji} = -Z_{ij}$ and $Z_{ii} = 0$ for $i = 1, \ldots, 2n$.
We can observe that
\begin{align*}
& \E[\Pf(Z_{ij}(t)) \vert \mathcal{F}_s]  = \sum_{\sigma \in \Pi_{2n}} \mathrm{sgn}(\sigma)\E\left[\prod_{i=1}^n Z_{\sigma(2i-1), \sigma(2i)}(t) \vert \mathcal{F}_s\right] \\
& =  \sum_{\sigma \in \Pi_{2n}} \mathrm{sgn}(\sigma) \prod_{i=1}^n \E[\E[M_{u, v}((Y_{\sigma(2i-1)}(T), Y_{\sigma(2i)}(T))  \vert \mathcal{F}_t ] \vert \mathcal{F}_s] \\
& = \Pf(Z_{ij}(s))
\end{align*}
and so $(\mathrm{Pf}(Z_{ij}(s)): 0 \leq s \leq T)$ is a martingale with respect to $(\mathcal{F}_s : 0 \leq s \leq T)$.
It is bounded by the assumption that $(u(x)v(y):0 \leq x \leq y)$ is bounded.

Let $\tau$ be the time to the first annihilation in the system.
We need a property of Pfaffians, see~\cite{FTZ} that for an antisymmetric matrix $(a_i b_j : 1\leq i < j \leq 2n)$
we have
$
\Pf(a_i b_j : 1 \leq i < j \leq 2n)  = \prod_{i = 1}^n a_{2i-1} b_{2i}. 
$
Then,
\begin{align}
\label{pf1}
\E[\Pf(Z_{ij}(T)); \tau > T] & = \E[\Pf(u(Y_i(T)) v(Y_j(T))); \tau > T] \nonumber \\
& =  \E[\prod_{i \geq 1}u(Y_{2i-1}(T)) \prod_{i \geq 1} v(Y_{2i}(T))); \tau > T]  \nonumber \\
& = \E[M_{u, v}(Y(T)); \tau > T]. 
\end{align}
We next need the property that for an antisymmetric matrix $(a_{ij} : 1 \leq i, j \leq 2n)$
with $a_{ik} = a_{ik+1}$ for all $i \notin\{k, k+1\}$ and $a_{k, k+1} =1$ then
\begin{equation}
\label{pf_collision}
\Pf(a_{ij} : 1 \leq i, j \leq 2n)  = \Pf(a_{ij} : 1 \leq i, j \leq 2n, i, j \notin \{k, k+1\}). 
\end{equation}
Let $\sigma$ record the lower index
in the pair of particles that first annihilate and assume to start with that there is a unique such pair.
Then~\eqref{pf_collision} along with the inductive hypothesis and the Strong Markov property means that
\begin{align}
\label{pf2}
\E[\Pf(Z_{ij}(\tau)); \tau \leq T] & = \sum_{k=1}^{2n-1} \E[\Pf(Z_{ij}(\tau): 1 \leq i, j \leq 2n); \sigma = k, 
\tau \leq T] \nonumber \\
& = \sum_{k=1}^{2n-1} \E[\Pf(Z_{ij}(\tau): i, j \notin \{k, k+1\}); \sigma = k, \tau \leq T] \nonumber\\
& = \sum_{k=1}^{2n-1} \E[\E_{Y^{(k, k+1)}(\tau)}[M_{u, v}(Y(T))]; \sigma = k, \tau \leq T] \nonumber\\
& = \E[M_{u, v}(Y(T)); \tau \leq T]
\end{align}
where $Y^{(k, k+1)}(\tau)$ deletes the pair of particles indexed by $(k, k+1)$ and otherwise retains the spatial positions and future immigrations. If multiple pairs collide at the same time then all corresponding rows and columns can be removed from the Pfaffian by applying~\eqref{pf_collision} at each colliding pair.

Hence, combining~\eqref{pf1} and~\eqref{pf2}
\begin{align*}
  \E[M_{u, v}(Y(T))] = \E[\Pf(Z_{ij}(T \wedge \tau))] & = \E[\Pf(Z_{ij}(0))] \\
  & = \Pf(\E[M_{u, v}((Y_i(T), Y_j(T)))]).\qedhere
\end{align*}

\end{proof}

\subsection{Duality and exit measure}

The Brownian web is a system of coalescing Brownian motions started from every space-time position of $\mathbb{R}^2$ that is dual to a system of coalescing Brownian motions run backwards in time with the property that the forwards and backwards paths never cross. The uncountable set of starting positions can be interpreted by starting with a dense countable set of starting positions and using the non-crossing property to extend to an uncountable set either by the construction of a map involving suprema over the dense starting set in~\cite{Toth_Werner} or by taking closures of paths in~\cite{newman}. 
Toth and Werner~\cite{Toth_Werner} constructed a Brownian web with a boundary at $\R \times \{0\}$ where the boundary is absorbing at $[0, \infty) \times \{0\}$ and reflecting at $(-\infty, 0) \times \{0\}$. A recent work of Mar\^{e}ch\'e \cite{mareche} generalises the construction of the Brownian web to include more general boundaries where the boundary is determined by a pair $(\lambda, \chi)$. The paths lie in $\{(t, x) : x > \lambda(t))\}$ and $\chi$ is the point where the boundary transitions from reflection to absorption, meaning $\{t, x) :  x = \lambda(t), t \geq \chi\}$ is absorbing and 
$\{t, x) :  x = \lambda(t), t < \chi\}$ is reflecting. We always choose the point $\chi = 0$ and note that $\lambda(t) = g(t), t \geq 0$ and $\lambda(t) = 0, t < 0$ with $g$ continuous satisfies the conditions in~\cite{mareche}. We only use the paths for $t \geq 0$.
 
Consider coalescing Brownian motions started from an initial condition $\mu$ with law denoted $\pr^C_{\mu} $
and let $X_e^g$ denote the exit measure from $D^{g}$ embedded within the Brownian web in~\cite{mareche} with boundary $g$. 
 Consider the annihilating process $(Y(t))_{0 \leq t \leq T} = (Y_1(t), Y_2(t), \ldots)_{0 \leq t \leq T}$ 
 from Section~\ref{product_moments}
with particles immigrated from space-time positions 
$(T- t_{2n}, g(t_{2n})), \ldots, (T-t_1, g(t_1))  \in \partial \widehat D^{g, T}$ for $t_1 < t_2 < \ldots < t_{2n}$. 
We let $\pr_\mathbf{t}^{A, T}$ and $\E_{\mathbf{t}}^{A, T}$ denote the law 
and expectation for this annihilating system.
By Lemma~\ref{triple}, almost surely, at time $T$ there are an even number of remaining particle 
$Y_1(T) < Y_2(T) < \ldots$ and we can form a set-valued random variable
\[
S(T) = \bigcup_{i \geq 1}(Y_{2i-1}(T), Y_{2i}(T)) 
\]
with $S(T) = \emptyset$ if there are no particles remaining. 

\begin{proposition}
\label{toth_werner}
\[\pr_{\mu}^C(X_e^g((t_1, t_2) \cup \ldots \cup (t_{2n-1}, t_{2n})) = 0) =  \pr_\mathbf{t}^{A, t_{2n}}(\mu(S(t_{2n})) = 0). \]
\end{proposition}

\begin{proof}
This is a consequence of Mar\^{e}ch\'{e}~\cite{mareche}. The non-crossing property of the forwards and backwards lines in the Brownian web on $D^{g}$ means that
for the region $(t_1, t_2) \cup \ldots \cup (t_{2n-1}, t_{2n})$ to be empty in the exit measure, the backwards lines started from immigrated particles at the boundary
must enclose a region that is empty in $\mu$. Particles that coalesce in the backwards process enclose a region that cannot be entered by the forwards process so the backwards process may use annihilating interactions.
\end{proof}

This duality can be extended to mixed coalescing and annihilating Brownian motions as follows.

\begin{lemma}
\label{CABM_duality}
For $0 < \theta \leq 1$,
\[\E_{\mu}^{\mathrm{CABM}(\theta)}[(-\theta)^{X_e((t_1, t_2) \cup \ldots \cup (t_{2n-1}, t_{2n}))}] =  
\E_\mathbf{t}^{A, t_{2n}}[(-\theta)^{\mu(S(t_{2n}))}] \]
\end{lemma}

\begin{proof}
Starting from Proposition~\ref{toth_werner}, we can apply the thinning argument leading up to Equation (129) in~\cite{FTZ} unchanged to conclude the statement.
\end{proof}

\subsection{Pfaffian kernels}


\begin{proof}[Proof of Theorem~\ref{pfaffian_general_initial}]
From Lemma~\ref{CABM_duality} we have that for $0 < \theta \leq 1$,
\[\E_{\mu}^{\mathrm{CABM}(\theta)}[(-\theta)^{X_e((t_1, t_2) \cup \ldots \cup (t_{2n-1}, t_{2n}))}] =  
\E_\mathbf{t}^{A, t_{2n}}[(-\theta)^{\mu( S(t_{2n}))}]. \]
The right hand side is in the form of Lemma~\ref{product_moment} with $u(x) = (-\theta)^{-\mu[0, x)}$ and
$v(x) = (-\theta)^{\mu[0, x)}$. Therefore
\begin{equation*}
\E_{\mu}^{\mathrm{CABM}(\theta)}[(-\theta)^{X_e((t_1, t_2) \cup \ldots \cup (t_{2n-1}, t_{2n}))}] 
= \mathrm{pf}(\E_{(t_i, t_j)}^{A, t_j}[(-\theta)^{\mu( S(t_j))}]: i < j \leq 2n).
\end{equation*}
Let $H(s, t) = \E_{(s, t)}^{A, t}[(-\theta)^{\mu(S(t))}]$ 
where $\E_{(s, t)}^{A, t}$ denotes the law of a pair of annihilating particles started at space-time positions $(0, g(t)), (t-s, g(s))$ and reflected at $(g(t-u))_{0 \leq u \leq t}$.
Taking $t_1 = x_1, t_2 = x_1 + h, \ldots, t_{2n-1} = x_{n}, t_{2n} = x_n+h$ with $h < \min x_{j+1} - x_j$, and using the Remark involving Equation~(25)  in~\cite{GPTZ},
\[
 (-1)^{n} \E_{\mu}^{\mathrm{CABM}(\theta)}\left[\prod_{j=1}^n (1-(-\theta)^{X_e(x_j, x_j+h)})\right] = 
\mathrm{Pf}(\mathbf{B}(x_i, x_j): 1\leq i , j \leq n)
\]
where $\mathbf{B}$ has off-diagonal blocks for $i < j$, \[
\left(\begin{matrix} H(x_i, x_{j}) &  H(x_{i}, x_{j}+h)\\
 H(x_i+h, x_{j}) & H(x_i+h, x_{j}+h) \end{matrix}\right)
 \]
 and $\mathbf{B}_{2i-1 2i} = H(x_{i}, x_{i}+h) -1$ for $i = 1,\ldots, n$.
To isolate the sign discontinuity, let $K(s, t) = H(s, t)-1$ for $s < t$, and apply conjugations to reach 
\begin{align}
\label{pf_eq}
& h^{-n} \E_{\mu}^{\mathrm{CABM}(\theta)}\left[\prod_{j=1}^n (1-(-\theta)^{X_e(x_j, x_j+h)})\right] 
\\
&= \mathrm{pf}\left(\left(\begin{matrix} K(x_i, x_{j}) + \mathrm{sgn}(x_j - x_i) &  -\Delta_2 K(x_{i}, x_{j})\\
 -\Delta_1 K(x_{i}, x_{j})& \Delta_{1} \Delta_{2} K(x_i, x_{j}) \end{matrix}\right) : 1 \leq i \leq j \leq n\right) \nonumber
\end{align}
where $\Delta_1 f(x, y) = h^{-1}(f(x+h, y)-f(x, y))$ and $\Delta_2 f(x, y) = h^{-1}(f(x, y+h)-f(x, y))$.
For $g \in C[0,\infty) \cap W^{1,2}_{\mathrm{loc}}((0, \infty))$, we justify taking limit $h \downarrow 0$ in Appendix \ref{app}
and obtain for almost every $x_1,\ldots, x_n$,
\begin{align*}
& (1+\theta)^n \rho_n^{\mathrm{CABM}}(x_1, x_2, \ldots, x_{n})\\
& = \mathrm{pf}\left(\left(\begin{matrix} K(x_{i}, x_{j})+\mathrm{sgn}(x_j - x_i) & -D_2 K(x_{i}, x_{j})  \\
-D_1 K(x_{i}, x_{j}) & D_{12} K(x_{i}, x_{j}) \end{matrix}\right) : 1 \leq i \leq j \leq n
\right). 
\end{align*}
We are left to calculate the scalar kernel
\begin{align*}
K(s, t) & = \E_{(s, t)}^{A, t}[((-\theta)^{\mu(S(t))}-1)]\\
& = \int_{0 \leq y_1 < y_2} ((-\theta)^{\mu(y_1, y_2)}-1)  \text{det}\left(\begin{matrix} q_{s}(dy_1) & q_{t}(dy_1) \\
q_s(dy_2) & q_t(dy_2) \end{matrix} \right).
\end{align*}
To obtain the final expression we wait until the the second particle is immigrated into the system, apply the Markov property at this time and then use the Karlin McGregor formula to give the transition density of the two-particle system.  
The extension to a Poisson initial condition follows in the same way as~\cite{FTZ}.
\end{proof}

The case of the half-space entrance law on $[b, \infty)$ can be treated by taking a Poisson initial condition 
with intensity $\lambda(x) = \lambda \mathbf{1}_{\{x \geq b\}}$ and sending $\lambda$ to infinity. The kernel then simplifies to
\[K(s, t) = -\int_{b}^{\infty}  \text{det}\left(\begin{matrix} \int_{[0, y_2)} q_s(dy_1)  & \int_{[0, y_2)} q_t(dy_1)  \\
q_s(dy_2) & q_t(dy_2) \end{matrix} \right) 
\]
We now specialise to the square-root boundary $g(t) = a\sqrt{t}$ for $a \in \R$.
Let $\phi_t(\cdot)$ denote the density at time $t$ of a Brownian motion reflected at $(a\sqrt{t-s})_{0 \leq s \leq t}$
started from $a\sqrt{t}$. Then $\phi$ is related to $\rho$ by the following Lemma.
\begin{lemma}
For any $v, x \in \mathbb{R}$,
\[be^v \phi_{b^2e^{-2x}}(be^v) = \rho(v+ x)\]
\end{lemma}

\begin{proof}
By the above, $\phi_t(y) = t^{-1/2} f(yt^{-1/2})$ where $f$ is the density of $M_a$ and $\rho(x) = e^x f(e^x)$ where $\rho$ is the density of $\log M_a$.
Combining these establishes the Lemma.
\end{proof}

\begin{proof}[Proof of Corollary \ref{pfaffian_thm}]
Let $y_2 = be^v, y_1 = be^z, s = b^2 e^{-2x_1}, t = b^2 e^{-2x_2}$. The push-forward point process by the map $\Phi(x) = -\frac{1}{2} \log(x/b^2)$ with $\Phi^{-1}(x) = b^2 e^{-2x}$ is a Pfaffian point process with kernel 
\begin{align*} 
K(x_1, x_2) & = \int_0^{\infty} \text{det}\left(\begin{matrix}  \int_{-\infty}^{v} be^{z} \phi_{b^2e^{-2x_1}}(be^{z}) dz &  \int_{-\infty}^{v} be^{z} 
\phi_{b^2e^{-2x_2}}(be^{z}) dz \\
be^{v} \phi_{b^2 e^{-2x_1}}(be^v) & be^v \phi_{b^2e^{-2x_2}}(be^{v}) \end{matrix} \right) dv\\
& = \int_0^{\infty} \text{det}\left(\begin{matrix}  \int_{-\infty}^{v} \rho(x_1 + z) dz &  \int_{-\infty}^{v} 
\rho(x_2+z)dz \\
\rho(x_1 + v) & \rho(x_2 + v) \end{matrix} \right) dv \\
& = \int_{-\infty}^{0} \text{det}\left(\begin{matrix}  \int_{-\infty}^{x_1-v} \rho(z) dz &  \int_{-\infty}^{x_2-v} 
\rho(z)dz \\
\rho(x_1 - v) & \rho(x_2 - v) \end{matrix} \right) dv.\qedhere
\end{align*}
\end{proof}

\section{Proof of Theorem \ref{thm:main}}
\label{sec:asy}

\begin{proof}
We apply Theorem 3 of~\cite{FTZ} to the kernel in Corollary~\ref{pfaffian_thm}. First observe that $\mathbf{K}$ is in derived form and is in form of equation (10) of~\cite{FTZ}. To establish the required conditions on $\rho$, we first note that $\rho$ is a probability density function of the random variable $\log M_a$. The condition that $\rho \in \C^1(\mathbb{R}) \cap H^1(\mathbb{R}) \cap L^{\infty}(\mathbb{R})$ can be proved as a consequence of \eqref{parabolic_identity}
and the estimate that there exists $C_a > 0$ such that
\begin{equation}
\label{fourier_estimate}
\left\lvert \frac{1}{D_{ik}(a)} \right\rvert \leq  C_a \exp(-\pi \lvert k \rvert/4 + C_a \sqrt{\lvert k \rvert}), \qquad k \in (-\infty, -1] \cup [1, \infty),
\end{equation}
see Equation~(4.3) and~(4.4) in~\cite{olver}.
The required moment conditions on $\log M_a$ hold as a consequence of \eqref{parabolic_identity}.

For $0 < \theta < 1$ and any $a \in \mathbb{R}$ there is a unique root \(\phi_{\theta,a}\in(0,\alpha_a)\) of $\beta e^{-a^2/2} =  D_{\phi_{\theta, a}}(a) D_{-\phi_{\theta, a}}(a).$
This follows since $\nu \rightarrow D_{\nu}(a) D_{-\nu}(a)$ is strictly decreasing on $(0, \alpha_a)$. To prove this let
$X, X'$ be two independent random variable which are equal in distribution to $\log M_a$. Then 
\begin{align}
\label{unique_root}
\frac{d}{d\nu} \frac{e^{-a^2/2}}{D_{\nu}(a) D_{-\nu}(a)}  & = \frac{d}{d \nu}\E[e^{\nu X}] \E[e^{-\nu X'}] \nonumber \\
& = \E[(X - X')\sinh(\nu(X-X'))] > 0. 
\end{align}

Hence, all conditions of Theorem 3 in~\cite{FTZ} are satisfied. 
Define $\zeta(z) = \int_{\mathbb{R}} \rho(w) \rho(w-z) dw$.
Let $\hat{\zeta}(k) = \int e^{ikx} \zeta(x) dx$. Introduce the notation, for $k \in \mathbb{R}$,
\begin{align*}
\hat{\rho}(k) & = \E[e^{ik \log M_a}] = \E[M_a^{ik}] = \frac{e^{-a^2/4}}{D_{-ik}(a)}  \\
\hat{\zeta}(k) & = \E[e^{ik \log M_a}]\E[e^{-ik \log M_a}] = \frac{e^{-a^2/2}}{D_{ik}(a)D_{-ik}(a)}.
\end{align*}
The exponents are expressed in terms of Remark 3 in~\cite{FTZ} in terms of the function
\begin{align*}
\ell(p, k) & = \log(1- 4p(1-p)\hat{\zeta}(k))\\
L(p, x) &= \frac{1}{2\pi} \int_{\mathbb{R}} e^{-ikx} \ell(p, k) dk.
\end{align*}
The leading order exponent is given in \cite{FTZ} by 
$\phi_{\theta, a} - \frac{1}{2} L((1+\theta)^{-1}, 0)$; in our variables this leads to the leading order exponent stated in Theorem~\ref{thm:main}.

For the constant term we introduce notation 
\begin{align*}
m(\phi_{\theta, a}) & = \frac{e^{-a^2/4}}{D_{-\phi_{\theta, a}}(a)} \\
\Lambda(\phi_{\theta, a}) & = \log(m(\phi_{\theta, a})m(-\phi_{\theta, a})) \\
\Lambda'(\phi_{\theta, a}) & = \frac{\partial_\nu D_{\nu}(a) \vert_{\nu = -\phi_{\theta, a}}}{D_{-\phi_{\theta, a}}(a)} -  
\frac{\partial_\nu D_{\nu}(a) \vert_{\nu = \phi_{\theta, a}}}{D_{\phi_{\theta, a}}(a)}\\
\chi(k) & = -\frac{1}{2} \left[\frac{\partial_\nu D_{\nu}(a) \vert_{\nu = ik}}{D_{ik}(a)} +
\frac{\partial_\nu D_\nu(a) \vert_{\nu = -ik}}{D_{-ik}(a)} \right], \qquad k \in \mathbb{R}.
\end{align*}
 The constant terms are \begin{align*}
c(1, a)
  = & \frac14\log(\sigma^2)-\frac{1}{4}\log(2)-\frac\gamma2- \frac{1}{2}\int_0^\infty\log x\,
       \frac{d}{dx}\bigl[x^2L(1/2, x)^2\bigr]d x \nonumber \\
 & \qquad +\frac1{4\pi}\int_\R\chi(k)\ell(1/2, k)d k
\end{align*}
where $\sigma^2 = \int_{\R} x^2 \zeta(x) dx$ and $\gamma = \int_0^{\infty} e^{-x} \log(x) dx$ is the Euler-Mascheroni constant. An equivalent form, using the above integral representation for Euler's constant and integration by parts is 
\begin{align}
 \label{constant2}
c(1, a) = & \frac14\log(\sigma^2)-\frac{3}{4}\log(2)+ \frac{1}{2} \int_0^{\infty} \left(xL(1/2, x)^2 - \frac{(1-e^{-x})^2}{x}\right) dx \nonumber\\
& + \frac{1}{4\pi} \int_{\R} \chi(k) \ell(1/2, k) dk.
\end{align}
For $0 < \theta < 1$, with $p = (1+\theta)^{-1}$,
\begin{align}
\label{constant1}
c(\theta, a)
 & =\log \left(\frac{\sqrt{2p-1}}
 {4\sqrt p(1-p)\phi_{\theta, a} \Lambda'(\phi_{\theta, a})m(\phi_{\theta_a})}\right)
+ \frac12\int_0^\infty xL(p, x)^2dx  \\  &\hspace{7mm} 
 +\frac1{4\pi}\int_\R
 \left[\frac{4\phi_{\theta, a}}{\phi_{\theta, a}^2+k^2}+\chi(k)\right]
 \ell(p, k)dk. \nonumber \qedhere
\end{align}
\end{proof}
To check that $\lim_{\theta \uparrow 1} c(\theta, a) = c(1, a)$, 
it is convenient to note the following alternative expression for $0 < \theta < 1$,
\begin{align*}
 c(\theta, a) & =\log \left(\frac{(2p-1)^{5/2}(1+\phi_{\theta, a})}
 {2\sqrt p(1-p)\phi_{\theta, a}^{3/2} \Lambda'(\phi_{\theta, a})m(\phi_{\theta, a})}\right) \\
 & +\frac{1}{4\pi}\int_\R \frac{4\phi_{\theta, a}}{\phi_{\theta, a}^2 + k^2} \log\left(\frac{1-\beta \hat{\zeta}(k)}{(1-\beta)(1+k^2/\phi_{\theta, a}^2)}\right)dk
\\  &  + \frac12\int_0^\infty \left( xL(p, x)^2 - \frac{(e^{-x} - e^{-\phi_{\theta, a} x})^2}{x} \right)dx  +\frac{1}{4\pi}\int_\R \chi(k)
 \ell(p, k)dk.
  \nonumber \qedhere
\end{align*}
Note first $\Lambda(\phi_{\theta, a}) \sim 1+\phi_{\theta, a}^2 \sigma^2/2$ as $\theta \uparrow 1$. From this we find $\phi_{\theta, a} \sim \sqrt{2}(2p-1)/\sigma$ and then $m(\phi_{\theta, a})\sim 1$ as $\theta \uparrow 1.$
Putting this together, the first term above converges to $1/4\log(\sigma^2)-3/4\log(2)$. 
The second term vanishes
and the final two terms converge to the corresponding terms in \eqref{constant2}.

\appendix

\section{Existence of joint intensities}
\label{app}
Here, we justify taking a limit $h \downarrow 0$ 
in~\eqref{pf_eq}. Our starting point is that the joint intensities of the exit measure in the case $g = 0$ exist, see~\cite{FTZ}.
The condition $g \in W^{1, 2}_{\text{loc}}((0, \infty))$ means that we can subtract the boundary from the particle system and interpret the drift as a change of measure by Girsanov's theorem. This can be applied locally to particles near the boundary and means that we can deduce existence of the joint intensities for the exit measure from $D^g$ from their existence in the case $g = 0$. 

We next check the joint intensities are locally integrable by proving this for the coalescing system with the bound then transferred by embedding. 
Let $0 < s < t \leq T$. 
Let $X_s$ denote the fixed time particle positions of coalescing Brownain motion started from $\mu$ at time $s$. 
Let $M = \sup_{r \in [s, t]} g(r)$ and $m = \sup_{r \in [s, t]} B(s) - B(r)$. Then for any $n \geq 1$, by the embedding in the Brownian web,
\[
\E_{\mu}^C[(X_e^g(s, t))^n] 
\leq \E_{\mu}^C[X_s(g(s), m+M)^n] < \infty 
\]
since the fixed time particle point process satisfies $\rho_s^{(n)}(x_1, \ldots, x_n) \leq Cs^{-n/2}$ by~\cite{TZ}.

Taking a single interval in \eqref{pf_eq} we have \[h^{-1} \E[(-\theta)^{X_e(s, t+h)}-1] = h^{-1} K(s, t+h).\]
Let $s > 0$ and define the signed measure $\nu_s(A) = \E[\int_A (-\theta)^{X_e(s, u)} X_e(du)]$ for $A \subset (s, \infty)$. By summing over the points in a realisation $X_e$ and then taking expectations,
\[
(K(s, t+h) - K(s, t)) = -(1+\theta)\nu_s((t, t+h)).
\]
The existence of locally integrable joint intensities implies that $\nu_s$ is absolutely continuous, hence $t \rightarrow K(s, t)$ is locally absolutely continuous and $\partial_t K(s, t) = -(1+\theta) d \nu_s/dt$ exists for a.e. $t > s$.
In a similar way $\partial_s K(s, t)$ exists a.e. with both terms being limits of finite differences in~\eqref{pf_eq}.
Next, consider the signed measure 
\[
\nu(du, dv) = \E[(-\theta)^{X_e(u, v)} X_e^{[2]}(du, dv)], \quad u < v.
\] 
By the existence of joint intensities, this has a density $r \in L^1_{\mathrm{loc}}$.
Then for each fixed $s < s+h < t < t+h$, almost surely there are no particles at the endpoint and 
we have the following counting identity 
\begin{align*}
& (-\theta)^{X_e(s+h, t+h)}-(-\theta)^{X_e(s, t+h)}-(-\theta)^{X_e(s+h, t)} +(-\theta)^{X_e(s, t)}\\
& = -(1+\theta)^2 \int_s^{s+h} \int_t^{t+h} (-\theta)^{X_e(u, v)} X_e^{[2]}(du, dv).
\end{align*}
Taking expectations,
\begin{align*}
& K(s+h, t+h)-K(s, t+h)-K(s+h, t) + K(s, t)\\
&=-(1+\theta)^2 \int_s^{s+h} \int_t^{t+h} r(u, v) du dv.
\end{align*}
Hence, $\Delta_1 \Delta_2 K(s, t) \rightarrow -(1+\theta)^2 r(s, t)$ as $h \downarrow 0$ a.e. and this is the meaning 
we assign to $\partial_s \partial_t K$ in the derived form of the kernel.
At the diagonal, a.e. we have in a similar manner the existence of the limit
\[-\lim_{h \downarrow 0} h^{-1} K(x, x+h) = \lim_{h \downarrow 0} h^{-1}\E[1-(-\theta)^{X(x, x+h)}] = 
(1+\theta)\rho^{(1)}(x).
\]
Hence, we can take a limit of~\eqref{pf_eq} with the interpretation that both sides are defined 
and the limiting equality holds almost everywhere.

\bibliographystyle{abbrv}
 \bibliography{CABMs_square_root}

\end{document}